\documentclass[final,5p,times,twocolumn]{elsarticle}

\usepackage{amsmath,amssymb,amsfonts,amsthm}
\usepackage{booktabs}
\usepackage{graphicx}
\usepackage{placeins}
\usepackage{xcolor}
\usepackage{listings}
\newtheorem{theorem}{Theorem}
\newtheorem{lemma}{Lemma}
\newtheorem{corollary}{Corollary}
\newtheorem{proposition}{Proposition}

\theoremstyle{definition}
\newtheorem{assumption}{Assumption}

\theoremstyle{remark}
\newtheorem{remark}{Remark}
\newcommand{\R}{\mathbb{R}}
\newcommand{\ip}[2]{\langle #1,#2\rangle}
\newcommand{\Xs}{X^{*}}
\newcommand{\fs}{f^{*}}

\journal{Extended arXiv Version}

\begin{document}

\begin{frontmatter}

\title{Non-Convexity and Gradient Errors in Nesterov Dynamics: A Lyapunov Approach with Indefinite Derivatives\\[10pt] {\large \textbf{***Extended arXiv Version***}}}

\author[iyte,nd]{G\"{o}khan \c{S}ahan\corref{cor1}\fnref{fn1}}
\ead{gsahan@iyte.edu.tr}

\author[nd]{Panos J. Antsaklis}

\cortext[cor1]{Corresponding author.}

\fntext[fn1]{G.~\c{S}ahan is currently a Visiting Faculty member at the
Department of Electrical Engineering, University of Notre Dame, Notre Dame,
IN 46556, USA.}

\address[iyte]{Izmir Institute of Technology, Computational Science and
Engineering Program, and Department of Mathematics, 35430, Urla, Izmir, T\"{u}rkiye}

\address[nd]{Department of Electrical Engineering, University of Notre Dame,
Notre Dame, IN 46556, USA}

\begin{abstract}
The convergence of Nesterov's accelerated method may be affected by both nonconvexity of the objective function and errors in gradient information. In this work, we investigate under what conditions convergence is preserved when these two difficulties occur simultaneously. We consider the classical continuous-time Nesterov dynamics with damping $3/t$ and use a Lyapunov approach that allows the derivative of the normalized energy to change sign. We introduce a relative measure of the convexity defect along the trajectory and derive an energy bound that accounts for both the convexity defect and the perturbation. Under weighted integrability conditions, the classical $O(t^{-2})$ objective-value rate is preserved. For relative perturbations, we obtain less restrictive sufficient conditions and a joint integral condition that permits temporary violations of the pointwise threshold. In particular, for gradient errors satisfying $\|\delta(t)\|\le c(t)\|\nabla f(X(t))\|/t$, we derive explicit convergence conditions without requiring the error to be parallel to the gradient. For $\gamma$-quasar-convex objectives with $L$-Lipschitz gradient and constant envelope $c$, the sufficient threshold is $c\sqrt L<2\sqrt\gamma$, with an explicit polynomial convergence rate. We also derive logarithmically weighted amplitude and duty-cycle conditions for intermittent errors. The examples illustrate how the conditions can be verified a priori and how convergence can occur despite temporary increases of the normalized energy. In general, the conditions depend on the trajectory and do not require uniqueness of the global minimizer.
\end{abstract}


\end{frontmatter}

\section{Introduction}

The Nesterov accelerated method is a first-order optimization method designed for convex optimization. It achieves an $O(k^{-2})$ convergence rate for smooth convex problems, which improves the standard worst-case rate of gradient descent \cite{Nesterov,Nesterov2004}. The extrapolation step introduced by Nesterov in 1983 achieves this acceleration by incorporating momentum from previous iterations. Its continuous-time counterpart, a second-order ODE with damping $3/t$, has been studied extensively \cite{su2016differential,attouch2018fast}. More recently, He and Fang \cite{HeFang2027} extended Nesterov acceleration to strongly
convex--strongly concave bilinear saddle point problems, establishing convergence rates in both discrete and continuous time through Lyapunov analysis.

However, in practical applications, gradient information may not be exact, and preserving the convergence speed in the presence of gradient errors is an important issue. Nesterov's accelerated method can be more sensitive to gradient errors than gradient descent \cite{aybat}. Studies of noise amplification reveal a trade-off between convergence speed, robustness and final solution accuracy \cite{Mohammadi,CanMert}. This trade-off has been analyzed using an $L_2$-gain metric for square-summable errors \cite{mert}, integral quadratic constraints \cite{Lessard}, and Lyapunov-based design of algorithms with tunable parameters under strong convexity \cite{vanscoy2021speedrobustness}. Other studies examine stochastic and biased gradient errors \cite{Mohammadi,Devolder2014,Loizou,Alecsa}. Vasin et al.\ \cite{VasinEtAl2023} investigate error accumulation under absolute and relative gradient errors for convex and strongly convex optimization, while Kornilov et al.\ \cite{KornilovEtAl2025} establish improved bounds on admissible relative errors that preserve accelerated convergence.

Gradient error is not the only difficulty; the convexity assumption also plays an important role in the convergence analysis. When the objective function is not convex, the classical Lyapunov energy may not decrease, and the convergence speed may be affected. Accelerated convergence has also been established under weaker conditions than convexity, such as quasar-convexity and other geometric conditions \cite{GuptaWojtowytsch2025,WangWibisono2023,HinderSidfordSohoni2020,HermantEtAl2024,HermantEtAl2025}. Gupta and Wojtowytsch \cite{GuptaWojtowytsch2025} study benignly non-convex landscapes under a strong aiming condition and also consider stochastic gradient estimates in discrete-time schemes. Their continuous-time analysis uses constant damping. Gao et al.\ \cite{GaoSunHe2026} study perturbed inertial dynamics with implicit Hessian-driven damping under strong quasiconvexity and a global quasar-type inequality. Related perturbed inertial dynamics under quasi-strong convexity are studied in \cite{AujolDossalRondepierre2022}.

For convex objectives, Attouch, Chbani and Riahi \cite{attouch2} investigate Nesterov-type dynamics with damping $\alpha/t$, obtaining objective-value rates $O(t^{-2\alpha/3})$ for $\alpha\le3$ and $O(t^{-2})$ for $\alpha\ge3$. Attouch et al.\ \cite{attouch2018fast} show that the latter rate is preserved under perturbations satisfying $\int_{t_0}^\infty t\|g(t)\|\,dt<\infty$; for $\alpha>3$ they also establish weak convergence of trajectories. Perturbed inertial dynamics under more general damping and geometric conditions are studied in \cite{sebbouh2021nesterov}.

The main question addressed in this paper is whether Nesterov dynamics can still achieve convergence when the objective function is nonconvex and the gradient information is inexact. More specifically, we study the classical continuous-time Nesterov dynamics with damping $3/t$ in the presence of both gradient errors and violations of the convexity inequality relative to a global minimizer. Our aim is to establish sufficient conditions for the convergence of the objective value to its minimum. Using Lyapunov functions with indefinite derivatives \cite{Sahan2020,zhou2016asymptotic}, we do not require the normalized energy to be nonincreasing. The main contributions are as follows.
\begin{enumerate}
\item Using a condition that measures the convexity defect relative to the objective-value gap, Theorem~\ref{thm:main} bounds the Lyapunov energy jointly in terms of this defect and the energy-enhancing part of the perturbation. Under appropriate integrability conditions, the $O(t^{-2})$ rate is preserved. The convex case of Corollary~\ref{cor:rates} recovers the result of \cite{attouch2018fast} for $\alpha=3$.
\item Theorem~\ref{thm:threshold} and Corollary~\ref{cor:graderr} provide quantitative sufficient conditions for convergence under simultaneous convexity violations and relative perturbations. By retaining the two components of the Lyapunov energy, we obtain less restrictive thresholds than those obtained by bounding the components separately. For time-varying relative gradient errors, a quadratic-form estimate yields a joint integral condition that allows temporary violations of the pointwise threshold. A constant error envelope and quasar-convexity yield an explicit sufficient threshold as a special case.
\item We show how the geometric condition can be verified on an invariant region, even when global quasar-convexity fails. Proposition~\ref{prop:intermittent} further provides a logarithmically weighted amplitude and duty-cycle condition for intermittent relative gradient errors, allowing repeated violations of the pointwise sufficient threshold.
\end{enumerate}
In general, the sufficient conditions depend on the trajectory and the chosen global minimizer. We restrict the analysis to objective-value convergence for the continuous-time dynamics and we do not study discrete algorithms or convergence of the trajectories in general.

Section~2 introduces the problem formulation and standing assumptions. Section~3 presents the convergence results for additive and relative perturbations. Section~4 illustrates the results through nonconvex objectives and intermittent relative gradient errors. Section~5 discusses limitations and conclusions.

\section{Problem Formulation}
\label{sec:setting}

Consider the unconstrained minimization problem:
\begin{equation*}
\min_{X \in \mathbb{R}^n} f(X)
\end{equation*}
where $f: \mathbb{R}^n \to \mathbb{R}$ is continuously differentiable, and $X^* \in \mathbb{R}^n$ denotes a chosen global minimizer with optimal value $f^* \triangleq f(X^*)$.

We assume the existence of a global minimizer but not its uniqueness. Neither $\Xs$ nor $\fs$ needs to be known to generate the trajectory. If there is more than one global minimizer, the energy and the relative bounds below are defined with respect to the chosen $\Xs$.

To model Nesterov's accelerated gradient method in continuous time, Su, Boyd, and Candès \cite{su2016differential} proposed the second-order non-autonomous ordinary differential equation (ODE):

\begin{equation}
\ddot X+\frac3t\dot X+\nabla f(X)=0 .
\label{eq:sbc}
\end{equation}
with $t_0>0$ and initial conditions $X(t_0) = X_0 \in \mathbb{R}^n$ and $\dot{X}(t_0) = \dot{X}_0 \in \mathbb{R}^n$. 
Su, Boyd, and Candès \cite{su2016differential} proposed the following Lyapunov function:
\begin{equation}
V(t)=t^2\big(f(X(t))-\fs\big)+2\|v(t)\|^2,
\label{eq:V}
\end{equation}
where the momentum variable is
\begin{equation}
v(t)=X(t)-\Xs+\frac t2\dot X(t).
\label{eq:v}
\end{equation}

The initial energy is $V(t_0)=t_0^2\big(f(X_0)-\fs\big)+2\|X_0-\Xs+\frac{t_0}2\dot X_0\|^2$. Since $f-\fs\ge0$, we have
\begin{equation}
V\ge2\|v\|^2\ge0
\quad\text{and}\quad
V\ge t^2\big(f(X)-\fs\big),
\label{eq:Vineq}
\end{equation}
which will be used throughout.

For the unperturbed equation \eqref{eq:sbc}, differentiating \eqref{eq:V} gives
\[
\dot V=2t\big(f(X)-\fs-\ip{\nabla f(X)}{X-\Xs}\big).
\]
If $f$ is convex, the expression in parentheses is nonpositive. Thus $\dot V\le0$, and \eqref{eq:Vineq} gives $f(X(t))-\fs\le V(t_0)/t^2$. This is the classical convergence estimate.

However, to obtain convergence of $f(X(t))$ to $\fs$, we do not need $V$ to be nonincreasing. Motivated by the indefinite Lyapunov function approach \cite{zhou2016asymptotic,zhou2016IET,Sahan2020,SahanOzdemir2024}, we consider the more general inequality
\[
\dot V(t)\le m(t)V(t),
\]
where $m$ is locally integrable and may take positive as well as negative values. By Gr\"onwall's inequality and \eqref{eq:Vineq},
\begin{align*}
f(X(t))-\fs &\le \frac{V(t)}{t^2}\\
&\le \frac{V(t_0)}{t^2}\exp\Big(\int_{t_0}^t m(s)\,ds\Big)\\
&=\frac{V(t_0)}{t_0^2}\exp\Big(\int_{t_0}^t(m(s)-2/s)\,ds\Big).
\end{align*}
Thus the rate $O(t^{-2})$ is preserved if the integral of $m$ is bounded above. Even if this integral is unbounded above, convergence follows if
\[
\int_{t_0}^t(m(s)-2/s)\,ds\longrightarrow-\infty.
\]
Equivalently, if $W(t)=V(t)/t^2$, then
\[
\dot W(t)\le (m(t)-2/t)W(t),\qquad f(X(t))-\fs\le W(t).
\]
Even when the upper bound $m$ is nonnegative, the coefficient $m(t)-2/t$ may change sign. We use \(W\) to bound the objective gap.

The aim of this work is to obtain such bounds when the convexity inequality is violated and the gradient has errors. We also consider additive perturbations for which a bound involving $\sqrt V$ is more suitable.

We therefore study the equation
\begin{equation}
\ddot X+\frac3t\dot X+\nabla f(X)=\delta(t),\qquad t\ge t_0>0,
\label{eq:perturbed}
\end{equation}
with the same initial conditions, where $\delta$ is continuous. It can model noise, a gradient error, or an unknown part of the model. To measure the violation of the convexity inequality with respect to $\Xs$, we define
\begin{equation}
\beta(x)=f(x)-\fs-\ip{\nabla f(x)}{x-\Xs},
\label{eq:beta}
\end{equation}
and set $B(t)=\beta(X(t))$. If $f$ is convex, then $\beta\le0$ everywhere. The converse need not hold, since the inequality is only with respect to $\Xs$.

\begin{assumption}[Lipschitz gradient]
\label{ass:smooth}
The gradient $\nabla f$ is globally Lipschitz with constant $L>0$, that is, $\|\nabla f(x)-\nabla f(y)\|\le L\|x-y\|$ for all $x,y\in\R^n$.
\end{assumption}

Since $\delta$ is continuous and $t_0>0$, Assumption \ref{ass:smooth} guarantees that equation \eqref{eq:perturbed} has a unique solution on $[t_0,\infty)$ for any initial conditions, by standard ODE existence and uniqueness theory.

\begin{lemma}
\label{lem:identity}
Along every solution of \eqref{eq:perturbed}, the energy satisfies
\begin{equation}
\dot V(t)=2t\,B(t)+2t\ip{v(t)}{\delta(t)}.
\label{eq:identity}
\end{equation}
\end{lemma}
\begin{proof}
From \eqref{eq:v}, $\dot v=\frac32\dot X+\frac t2\ddot X$. Substituting \eqref{eq:perturbed} for $\ddot X$, the terms in $\dot X$ cancel and
\[
\dot v=-\frac t2\nabla f(X)+\frac t2\delta.
\]
The choice of the damping coefficient $3$ and the factor $t/2$ in $v$ leads to this cancellation.

From \eqref{eq:V},
\[
\dot V=2t\big(f-\fs\big)+t^2\ip{\nabla f}{\dot X}+4\ip{v}{\dot v}.
\]
Substituting $\dot v$,
\[
4\ip{v}{\dot v}=-2t\ip{\nabla f}{X-\Xs}-t^2\ip{\nabla f}{\dot X}+2t\ip{v}{\delta}.
\]
The terms $t^2\ip{\nabla f}{\dot X}$ cancel, which gives \eqref{eq:identity}.
\end{proof}

Both terms in (7) may be positive. We first bound $B$ relative to the objective-value gap.

\begin{assumption}[Relative non-convexity]
\label{ass:rn}
There is a function $\varepsilon\colon[t_0,\infty)\to[0,\infty)$, measurable and bounded on every finite interval, such that for all $t\ge t_0$,
\begin{equation}
B(t)\le\varepsilon(t)\,\big(f(X(t))-\fs\big).
\label{eq:rn}
\end{equation}
\end{assumption}

The function $\varepsilon(t)$ bounds the violation of the convexity inequality with respect to $\Xs$ along the trajectory, relative to the objective-value gap. A bound of the form $B\le g(t)$ is also common, but it does not yield a differential inequality of the form $\dot V\le\mu V$ directly. By \eqref{eq:Vineq}, $t^2(f-\fs)\le V$, so \eqref{eq:rn} turns $2tB$ into a term $\frac{2\varepsilon}{t}V$. In the absence of perturbations, an absolute bound $B\le g(t)$ gives
\begin{align*}
\dot V&\le2tg(t),\\
f(X(t))-\fs&\le\frac{V(t_0)+2\int_{t_0}^t sg(s)\,ds}{t^2}.
\end{align*}
On the other hand, the relative bound gives
\begin{align*}
\dot V&\le\frac{2\varepsilon(t)}{t}V,\\
f(X(t))-\fs&\le\frac{V(t_0)}{t^2}\exp\Big(2\int_{t_0}^t\frac{\varepsilon(s)}s\,ds\Big).
\end{align*}
Integrability of $tg(t)$ in the first case, or of $\varepsilon(t)/t$ in the second, is sufficient to preserve the rate $O(t^{-2})$. Neither condition is necessary for convergence. The two bounds impose different conditions on $B$.

\begin{lemma}
\label{lem:eps_examples}
The following three cases satisfy Assumption~\ref{ass:rn}.
\begin{enumerate}
\item If $f$ is convex, we can take $\varepsilon=0$.
\item Let $\gamma\in(0,1]$. Suppose that for all $x$,
\begin{equation}
\ip{\nabla f(x)}{x-\Xs}\ge\gamma\big(f(x)-\fs\big).
\label{eq:quasar}
\end{equation}
We say that $f$ is \emph{quasar-convex with constant $\gamma$}. Then we can take $\varepsilon=1-\gamma$.
\item Suppose $\beta\le0$ on a set $\mathcal C$, and $\beta(x)\le\varepsilon_0(f(x)-\fs)$ for all $x$. Suppose the path lies in $\mathcal C$ except during time intervals $I_1,I_2,\dots$. Then we can take $\varepsilon(t)=\varepsilon_0$ on these intervals and $\varepsilon(t)=0$ otherwise.
\end{enumerate}
\end{lemma}
\begin{proof}
(1) Convexity implies $\beta\le0$.

(2) For $\gamma=1$, \eqref{eq:quasar} is the convexity inequality with respect to $\Xs$, and smaller $\gamma$ allows more non-convexity. From \eqref{eq:quasar}, $\beta=(f-\fs)-\ip{\nabla f}{x-\Xs}\le(1-\gamma)(f-\fs)$.

(3) On $\mathcal C$, $B\le0=\varepsilon(t)(f-\fs)$. On the intervals, $B\le\varepsilon_0(f-\fs)$ by hypothesis.
\end{proof}

We use the positive part of the inner product to add energy. Let $\ip{v}{\delta}_+$ denote the positive part of $\ip{v}{\delta}$, and set
\begin{equation}
\theta(t)=
\begin{cases}
t\,\dfrac{\ip{v(t)}{\delta(t)}_+}{\|v(t)\|}, & v(t)\ne0,\\[2mm]
0, & v(t)=0.
\end{cases}
\label{eq:theta}
\end{equation}
This function is measurable, and by Cauchy--Schwarz, $0\le\theta(t)\le t\|\delta(t)\|$.

\begin{table}[!t]
\centering
\caption{Main symbols.}
\label{tab:sym}
\footnotesize
\begin{tabular}{p{1.2cm}p{6.3cm}}
\toprule
Symbol & Meaning\\
\midrule
$v$ & momentum variable, \eqref{eq:v}\\
$V$ & energy, \eqref{eq:V}\\
$\beta(x),\ B(t)$ & convexity defect and its value along the trajectory, $B(t)=\beta(X(t))$\\
$\varepsilon(t)$ & relative non-convexity (Assumption~\ref{ass:rn})\\
$\Lambda(t)$ & the integral $\int_{t_0}^t\varepsilon(s)\,ds/s$\\
$\theta(t)$ & the part of the perturbation that adds energy, \eqref{eq:theta}\\
$\gamma$ & quasar-convexity constant\\
\bottomrule
\end{tabular}
\end{table}

\section{Main Results}

We first consider additive perturbations under Assumption~\ref{ass:rn}. We then introduce a relative bound on the perturbation to obtain a differential inequality linear in $V$.

\subsection{Additive Perturbations}

\begin{theorem}
\label{thm:main}
Let Assumption \ref{ass:rn} hold, and define
\[
\Lambda(t)=\int_{t_0}^{t}\frac{\varepsilon(s)}{s}\,ds.
\]
Then for all $t\ge t_0$,
\begin{equation}
\sqrt{V(t)}\le e^{\Lambda(t)}\Big(\sqrt{V(t_0)}+\frac1{\sqrt2}\int_{t_0}^{t}e^{-\Lambda(s)}\theta(s)\,ds\Big).
\label{eq:main}
\end{equation}
Consequently,
\begin{multline}
f(X(t))-\fs\le\frac{e^{2\Lambda(t)}}{t^2}\\
\times\Big(\sqrt{V(t_0)}+\frac1{\sqrt2}\int_{t_0}^{t}s\|\delta(s)\|\,ds\Big)^{2}.
\label{eq:main_norm}
\end{multline}
\end{theorem}

\begin{proof}
By Lemma~\ref{lem:identity} and \eqref{eq:rn},
\[
\dot V\le2t\,\varepsilon\,(f-\fs)+2t\ip{v}{\delta}.
\]
Since $\varepsilon\ge0$ and $t^2(f-\fs)\le V$, the first term is at most $\frac{2\varepsilon}{t}V$. For the second term, $2t\ip{v}{\delta}\le2\theta\|v\|\le\sqrt2\,\theta\sqrt V$, using $\|v\|\le\sqrt{V/2}$ from \eqref{eq:Vineq}. Hence
\begin{equation}
\dot V\le\frac{2\varepsilon(t)}{t}V+\sqrt2\,\theta(t)\sqrt V.
\label{eq:Vdot}
\end{equation}

The square-root map is not differentiable at zero, so direct differentiation of $\sqrt V$ there is not justified. For $\kappa>0$ set $W_\kappa=\sqrt{V+\kappa^2}$. This function is $C^1$, $W_\kappa\ge\sqrt V$, and $V/W_\kappa\le W_\kappa$. From \eqref{eq:Vdot},
\[
\dot W_\kappa=\frac{\dot V}{2W_\kappa}\le\frac{\varepsilon}{t}W_\kappa+\frac{\theta}{\sqrt2}.
\]
Multiplying by $e^{-\Lambda}$ gives $\frac{d}{dt}\big(e^{-\Lambda}W_\kappa\big)\le\frac1{\sqrt2}e^{-\Lambda}\theta$ for almost every $t$. Integrating from $t_0$ to $t$ and letting $\kappa\to0$ yields \eqref{eq:main}.

For \eqref{eq:main_norm}, use $f-\fs\le V/t^2$ from \eqref{eq:Vineq}, $\theta\le t\|\delta\|$, and $e^{-\Lambda}\le1$.
\end{proof}

From \eqref{eq:main} and \eqref{eq:Vineq}, a sufficient condition for objective-value convergence is
\begin{equation*}
\frac{e^{\Lambda(t)}}{t}\left(\sqrt{V(t_0)}+\frac1{\sqrt2}\int_{t_0}^t e^{-\Lambda(s)}\theta(s)\,ds\right)\longrightarrow0.
\end{equation*}
The following corollaries give particular conditions under which this bound yields a convergence rate.

\begin{corollary}[Decaying additive perturbations]
\label{cor:rates}
Suppose $\Lambda_\infty=\int_{t_0}^\infty\varepsilon(s)\,ds/s<\infty$ and $\int_{t_0}^\infty s\|\delta(s)\|\,ds<\infty$. Then $f(X(t))-\fs\le M/t^2$ for all $t\ge t_0$, where
\begin{equation*}
M=e^{2\Lambda_\infty}\Big(\sqrt{V(t_0)}+\tfrac1{\sqrt2}\int_{t_0}^\infty s\|\delta\|\,ds\Big)^2.  
\end{equation*}
\end{corollary}
\begin{proof}
Since $\varepsilon\ge0$, $\Lambda$ is nondecreasing and $e^{\Lambda(t)}\le e^{\Lambda_\infty}$. Also $e^{-\Lambda}\le1$ and $\theta(s)\le s\|\delta(s)\|$, so the integral in \eqref{eq:main} is bounded by $\int_{t_0}^\infty s\|\delta\|\,ds$. Substituting into \eqref{eq:main} gives $\sqrt{V(t)}\le e^{\Lambda_\infty}S_0$, where $S_0=\sqrt{V(t_0)}+\frac1{\sqrt2}\int_{t_0}^\infty s\|\delta\|\,ds$. Hence $V(t)\le e^{2\Lambda_\infty}S_0^2$, and \eqref{eq:Vineq} gives the claim.
\end{proof}

\begin{remark}
\label{rem:decaying}
Corollary~\ref{cor:rates} applies, in particular, to sufficiently fast decaying perturbations. For instance, if $f$ is convex (so $\varepsilon=0$ and $\Lambda_\infty=0$) and $\|\delta(t)\|\le\sigma t^{-p}$ with $p>2$, then $\int_{t_0}^\infty s\|\delta(s)\|\,ds\le\sigma\int_{t_0}^\infty s^{1-p}\,ds<\infty$, and hence $f(X(t))-\fs=O(1/t^2)$. A constant perturbation $\delta\equiv\sigma\neq0$ violates this condition (Remark~\ref{rem:constant_error}).
\end{remark}

\begin{remark}
\label{rem:negative}
If $\ip{v}{\delta}<0$, the perturbation contributes negatively to $\dot V$, but this does not necessarily imply that $V$ decreases, since $B$ may be positive. In deriving an upper bound on $\dot V$, we retain only the positive part of the perturbation through $\theta$.

For $V>0$, we can write $\dot V=2tB+\mu_\delta V$ with $\mu_\delta:=\frac{2t\ip{v}{\delta}}{V}$. Here $\mu_\delta$ can be negative, but it depends on the path, and $|\mu_\delta|\le\sqrt2\,t\|\delta\|/\sqrt V$. Since \(\mu_\delta\) depends on the trajectory, direct conditions on this coefficient are generally difficult to verify a priori.
\end{remark}

\begin{corollary}
\label{cor:regimes}
Let the assumptions of Theorem~\ref{thm:main} hold.
\begin{enumerate}
\item Suppose $\varepsilon=1-\gamma$ for all $t$, where $\gamma\in(0,1]$. Then $e^{\Lambda(t)}=(t/t_0)^{1-\gamma}$. If $\delta=0$,
\[
f(X(t))-\fs\le V(t_0)\,t_0^{-2(1-\gamma)}\,t^{-2\gamma}.
\]
In general,
\[
\sqrt{V(t)}\le\Big(\frac t{t_0}\Big)^{1-\gamma}\sqrt{V(t_0)}+\frac{t^{1-\gamma}}{\sqrt2}\int_{t_0}^{t}s^{\gamma}\|\delta(s)\|\,ds.
\]
The order $t^{-2\gamma}$ persists if $\int_{t_0}^\infty s^{\gamma}\|\delta(s)\|\,ds<\infty$.
\item Suppose $\varepsilon=\varepsilon_0$ on disjoint intervals $[a_k,b_k]$, with $\varepsilon_0\ge0$ and $t_0\le a_k\le b_k$, and $\varepsilon=0$ elsewhere. If
\[
\prod_k(b_k/a_k)^{\varepsilon_0}<\infty
\quad\text{and}\quad
\int_{t_0}^{\infty}s\|\delta(s)\|\,ds<\infty,
\]
then the rate $1/t^2$ is preserved. For $\varepsilon_0>0$, the first condition is equivalent to $\sum_k\ln(b_k/a_k)<\infty$. Each interval contributes a factor $(b_k/a_k)^{2\varepsilon_0}$ to the energy bound. In particular, when $\delta\equiv0$, only the first condition is needed.
\end{enumerate}
\end{corollary}
\begin{proof}
(1) Here $\Lambda(t)=(1-\gamma)\ln(t/t_0)$. For $\delta\equiv0$, Theorem~\ref{thm:main} gives $\sqrt{V(t)}\le(t/t_0)^{1-\gamma}\sqrt{V(t_0)}$, so $V(t)\le V(t_0)t_0^{-2(1-\gamma)}t^{2(1-\gamma)}$. Dividing by $t^2$ gives the rate. For $\delta\not\equiv0$, use $\theta\le t\|\delta\|$ and $e^{\Lambda(t)-\Lambda(s)}=(t/s)^{1-\gamma}$ in \eqref{eq:main}. The integral becomes $\frac{t^{1-\gamma}}{\sqrt2}\int_{t_0}^t s^\gamma\|\delta\|\,ds$.

(2) If $\varepsilon_0=0$, then $\Lambda_\infty=0$ and Corollary~\ref{cor:rates} applies directly. For $\varepsilon_0>0$, on the windows,
\[
\Lambda_\infty=\varepsilon_0\sum_k\ln(b_k/a_k)
=\ln\prod_k(b_k/a_k)^{\varepsilon_0}.
\]
The two stated integrability conditions therefore allow us to apply Corollary~\ref{cor:rates}, which gives $f(X(t))-\fs=O(1/t^2)$. Moreover, the contribution of each interval to the energy bound is
\[
e^{2\varepsilon_0\ln(b_k/a_k)}=(b_k/a_k)^{2\varepsilon_0}.
\]
\end{proof}

\begin{remark}[Logarithmic time]
\label{rem:dwell}
In part 2 of Corollary~\ref{cor:regimes}, the contribution of an interval \([a,b]\) to the energy bound is \((b/a)^{2\varepsilon_0}\), which depends on the ratio \(b/a\) rather than on its length. For a fixed interval length \(\tau\), this factor approaches one as \(a\to\infty\), since $(1+\tau/a)^{2\varepsilon_0}\to1$ as $a\to\infty$. Intervals $[2^k,2^k+\tau]$ for sufficiently large integers $k$ are allowed, because $\sum_k\ln(1+\tau2^{-k})<\infty$.

If one interval $[k,k+\tau]$, $0<\tau<1$, is placed at every integer $k$, then $\ln(1+\tau/k)\le\tau/k$ gives $\Lambda(t)\le C+\varepsilon_0\tau\ln t$ for sufficiently large $t$, with a constant $C$. Hence, if $\int_{t_0}^\infty s\|\delta(s)\|\,ds<\infty$ (in particular if $\delta=0$),
\[
f(X(t))-\fs=O\big(t^{-2(1-\varepsilon_0\tau)}\big).
\]
This gives a decaying rate when $\varepsilon_0\tau<1$; at $\varepsilon_0\tau=1$ it gives only a uniform bound, and for $\varepsilon_0\tau>1$ this estimate does not guarantee decay. When $\varepsilon_0\tau<1$, the rate degrades as the fraction $\tau$ of non-convex time grows.
\end{remark}

\subsection{A Sufficient Threshold for Non-Convexity and Perturbation}
\label{sec:threshold}

Let $w(t)=\sqrt{V(t)}/t$. By \eqref{eq:Vineq}, $w(t)^2\ge f(X(t))-\fs$, so $w^2$ bounds the gap from above. To obtain a differential inequality linear in $V$, we seek a bound on $\delta$ such that the perturbation term in \eqref{eq:identity} is also bounded by a multiple of $V/t$. In fact, if $\|\delta\|\le\rho\sqrt V/t^2$, then
\[
2t\ip{v}{\delta}\le 2t\sqrt{V/2}\,\frac{\rho\sqrt V}{t^2}=\frac{\sqrt2\rho}{t}V.
\]
We now impose a relative bound on the perturbation to obtain a differential inequality linear in \(V\).

\begin{assumption}[Relative perturbation]
\label{ass:pert}
There is a measurable function $\rho\colon[t_0,\infty)\to[0,\infty)$, bounded on finite intervals, such that for all $t\ge t_0$,
\begin{equation}
\|\delta(t)\|\le\frac{\rho(t)}{t}\,w(t).
\label{eq:relpert}
\end{equation}
\end{assumption}

\begin{theorem}
\label{thm:threshold}
Let Assumptions \ref{ass:rn} and \ref{ass:pert} hold. Define
\begin{equation}
q(\varepsilon,\rho)=
\begin{cases}
\displaystyle \varepsilon+\frac{\rho^2}{8\varepsilon},
& \varepsilon>0,\ \rho\le2\sqrt2\,\varepsilon,\\[2mm]
\displaystyle \frac{\rho}{\sqrt2}, & \text{otherwise},
\end{cases}
\label{eq:q_threshold}
\end{equation}
and put $\mu(t)=(q(\varepsilon(t),\rho(t))-1)/t$.
If $\lim_{t\to\infty}\int_{t_0}^t\mu(s)\,ds=-\infty$, then $f(X(t))-\fs\to0$. If moreover $q(\varepsilon(t),\rho(t))\le1-\eta$ for all $t\ge t_0$ and some $\eta>0$, then
\begin{equation}
f(X(t))-\fs\le\frac{V(t_0)}{t_0^{2}}\Big(\frac{t_0}{t}\Big)^{2\eta},\qquad t\ge t_0.
\label{eq:threshold_rate}
\end{equation}
\end{theorem}

\begin{proof}
Set $a=t^2(f(X(t))-\fs)$ and $b=2\|v(t)\|^2$, so $a+b=V$. For $V>0$, let $z=\sqrt{b/V}\in[0,1]$. Then $a=(1-z^2)V$. By Lemma~\ref{lem:identity} and Assumptions~\ref{ass:rn} and \ref{ass:pert},
\begin{align*}
\dot V &=2tB+2t\ip{v}{\delta}\\
&\le 2t\varepsilon(f-\fs)+2t\|v\|\,\|\delta\|\\
&\le \frac{2}{t}\left(\varepsilon a+\frac{\rho}{\sqrt2}\sqrt{bV}\right)\\
&=\frac{2V}{t}\left(\varepsilon(1-z^2)+\frac{\rho}{\sqrt2}z\right)\\
&\le\frac{2V}{t}\max_{0\le z\le1}\left\{\varepsilon(1-z^2)+\frac{\rho}{\sqrt2}z\right\}\\
&=\frac{2}{t}q(\varepsilon,\rho)V.
\end{align*}
For $\varepsilon>0$, the unconstrained maximizer is $z=\rho/(2\sqrt2\varepsilon)$. If it exceeds one, the maximum occurs at $z=1$. For $\varepsilon=0$, the maximum is $\rho/\sqrt2$. This gives \eqref{eq:q_threshold}. When $V=0$, $a=b=0$, and the same derivative bound holds without normalization.

The coefficient $2q/t$ is measurable and locally bounded. Applying the comparison argument introduced in Section~\ref{sec:setting}, we obtain
\begin{align*}
f(X(t))-\fs &\le \frac{V(t)}{t^2}\\
&\le\frac{V(t_0)}{t^2}\exp\Big(2\int_{t_0}^t\frac{q(\varepsilon(s),\rho(s))}{s}\,ds\Big)\\
&=\frac{V(t_0)}{t_0^2}\exp\Big(2\int_{t_0}^t\mu(s)\,ds\Big).
\end{align*}
The first claim follows. Under the pointwise bound, $\mu(s)\le-\eta/s$, which gives \eqref{eq:threshold_rate}.
\end{proof}

The bound in Theorem 2 depends on both \(\varepsilon\) and \(\rho\). In particular,
\[
q(\varepsilon,\rho)\le\varepsilon+\rho/\sqrt2,
\]
with strict inequality when both quantities $\varepsilon$ and $\rho$ are positive. Thus, retaining the two energy components in the estimate gives a less restrictive sufficient condition than bounding each component separately by $V$. For example, $\varepsilon=0.6$ and $\rho=0.8$ give $q=11/15<1$, whereas $\varepsilon+\rho/\sqrt2>1$. The integral condition allows temporary violations of the pointwise threshold. We do not claim that this threshold is necessary or sharp for the dynamics.

Equivalently, $W=V/t^2$ satisfies $\dot W\le2\mu(t)W$, where $\mu$ may change sign.

\subsection{Relative Gradient Errors}
\begin{lemma}
\label{lem:gradbound}
Under Assumption~\ref{ass:smooth}, for all $x$,
\[
\|\nabla f(x)\|^2\le2L\big(f(x)-\fs\big).
\]
\end{lemma}
\begin{proof}
By the descent lemma, $f(y)\le f(x)+\ip{\nabla f(x)}{y-x}+\frac L2\|y-x\|^2$. Take $y=x-\nabla f(x)/L$. Then $\fs\le f(y)\le f(x)-\frac1{2L}\|\nabla f(x)\|^2$.
\end{proof}

\begin{corollary}[Time-varying relative gradient errors]
\label{cor:graderr}
Let Assumptions \ref{ass:smooth} and \ref{ass:rn} hold. Suppose $\|\delta(t)\|\le c(t)\|\nabla f(X(t))\|/t$, where $c:[t_0,\infty)\to[0,\infty)$ is measurable and locally bounded. Define
\begin{equation}
q_g(\varepsilon,c,L)=\frac{\varepsilon+\sqrt{\varepsilon^2+c^2L}}{2}.
\label{eq:q_gradient}
\end{equation}
and set
\[
J(t)=\int_{t_0}^{t}\frac{q_g(\varepsilon(s),c(s),L)-1}{s}\,ds.
\]
\noindent\textit{(i) General time-varying case.} If $J(t)\to-\infty$ as $t\to\infty$, then $f(X(t))-\fs\to0$. If there is $\eta>0$ such that $q_g(\varepsilon(t),c(t),L)\le1-\eta$ for all $t\ge t_0$, then
\[
f(X(t))-\fs\le\frac{V(t_0)}{t_0^{2}}\Big(\frac{t_0}{t}\Big)^{2\eta},\qquad t\ge t_0.
\]
\noindent\textit{(ii) Constant-envelope case.} If $f$ is $\gamma$-quasar convex, with $0<\gamma\le1$, and $c(t)\equiv c\ge0$, then the sufficient condition
\[
c\sqrt L<2\sqrt\gamma
\]
guarantees $f(X(t))-\fs=O(t^{-2\eta})$, where
\[
\eta=\frac{1+\gamma-\sqrt{(1-\gamma)^2+c^2L}}{2}>0.
\]
\end{corollary}
\begin{proof}
With $a=t^2(f(X(t))-\fs)$ and $b=2\|v(t)\|^2$, Lemma~\ref{lem:gradbound} gives
\[
2t\ip{v}{\delta}\le2c(t)\|v\|\sqrt{2L(f-\fs)}
=\frac{2c(t)\sqrt L}{t}\sqrt{ab}.
\]
Therefore, by Lemma~\ref{lem:identity} and Assumption~\ref{ass:rn},
\begin{align*}
\dot V&\le\frac{2}{t}(\varepsilon a+c(t)\sqrt L\sqrt{ab})\\
&=\frac{2}{t}
\begin{bmatrix}\sqrt a&\sqrt b\end{bmatrix}
\begin{bmatrix}\varepsilon&c(t)\sqrt L/2\\c(t)\sqrt L/2&0\end{bmatrix}
\begin{bmatrix}\sqrt a\\\sqrt b\end{bmatrix}.
\end{align*}
The largest eigenvalue of the symmetric matrix is $q_g(\varepsilon(t),c(t),L)$. Since $a+b=V$, the Rayleigh quotient bound yields
\[
\dot V\le\frac{2}{t}q_g(\varepsilon(t),c(t),L)V.
\]
As in the proof of Theorem~\ref{thm:threshold}, Gr\"onwall's inequality gives
\begin{align*}
f(X(t))-\fs&\le V(t)/t^2\\
&\le\frac{V(t_0)}{t_0^2}e^{2J(t)}.
\end{align*}
The claims in (i) follow from this bound. For (ii), $\gamma$-quasar convexity allows us to choose $\varepsilon(t)=1-\gamma$. With $c(t)\equiv c$, the condition $q_g(1-\gamma,c,L)<1$ is equivalent to $c\sqrt L<2\sqrt\gamma$. Taking $\eta=1-q_g(1-\gamma,c,L)$ in (i) yields the stated rate.
\end{proof}

In Corollary 3, we use the objective gap directly to bound the gradient error, rather than replacing that gap by the full energy. In particular, $q_g(\varepsilon,c,L)\le q(\varepsilon,c\sqrt{2L})\le\varepsilon+c\sqrt L$. The first inequality follows from $\sqrt{ab}\le\sqrt{bV}$.

\begin{remark}
\label{rem:constant_error}
Constant additive perturbations need not preserve objective-value convergence. Take $f(x)=x^2/2$, so $\varepsilon=0$, and $\delta(t)\equiv\sigma\ne0$. Then $\ddot X+\frac3t\dot X+X=\sigma$, whose solutions converge to $\sigma$. Hence $f(X(t))-\fs\to\sigma^2/2\ne0$, so the sufficient convergence condition of Theorem~\ref{thm:threshold} cannot hold. Constant relative gradient errors are treated separately in Proposition~\ref{prop:constant_rel_error}. If $e(t)=c/t$, Corollary~\ref{cor:graderr} gives an explicit rate under a uniform bound $q_g(\varepsilon(t),c,L)\le1-\eta$ for some $\eta>0$.
\end{remark}

\begin{proposition}
\label{prop:constant_rel_error}
Let $e\in[0,1)$ be a constant and $\delta=e\nabla f$. Then \eqref{eq:perturbed} is equivalent to
\[
\ddot X+\frac3t\dot X+(1-e)\nabla f(X)=0,
\]
that is, to the unperturbed Nesterov dynamics of the rescaled objective $(1-e)f$. The function $(1-e)f$ has the same global minimizer $\Xs$ as $f$, and if $f$ is $\gamma$-quasar convex, then $(1-e)f$ is $\gamma$-quasar convex with the same $\gamma$. Consequently, the results of this section apply to $(1-e)f$ with $\delta\equiv0$; in particular, Lemma~\ref{lem:eps_examples} gives $\varepsilon=1-\gamma$ for $(1-e)f$. The original perturbation may require a growing $\rho(t)$ in Assumption~\ref{ass:pert}, so the threshold in Theorem~\ref{thm:threshold} need not hold. 
\end{proposition}
\begin{proof}
The equivalence is immediate, since $\nabla\big((1-e)f\big)=(1-e)\nabla f$. Because $1-e>0$ and $f\ge\fs$, we have $(1-e)f(x)\ge(1-e)\fs$ with equality at $\Xs$, so $\Xs$ minimizes $(1-e)f$. For quasar convexity,
\begin{align*}
&\ip{\nabla\big((1-e)f\big)(x)}{x-\Xs}\\
&\quad=(1-e)\ip{\nabla f(x)}{x-\Xs}\\
&\quad\ge(1-e)\gamma\big(f(x)-\fs\big)\\
&\quad=\gamma\Big((1-e)f(x)-(1-e)\fs\Big).
\end{align*}
\end{proof}

\begin{remark}[Critical defect at stationary points]
At a nonoptimal stationary point $\bar x$, $\beta(\bar x)/(f(\bar x)-\fs)=1$. Thus any admissible defect bound there is at least one. For the unperturbed dynamics initialized at $(\bar x,0)$, the trajectory is constant; the minimal bound $\varepsilon(t)=1$ gives $q_g(1,0,L)=1$, and the integral convergence condition fails. This explains why the sufficient condition fails at nonoptimal stationary points.
\end{remark}

\section{Applications}
\label{sec:applications}

\begin{figure*}[!htbp]
\centering
\includegraphics[
    width=\textwidth,
    height=0.42\textheight,
    keepaspectratio
]{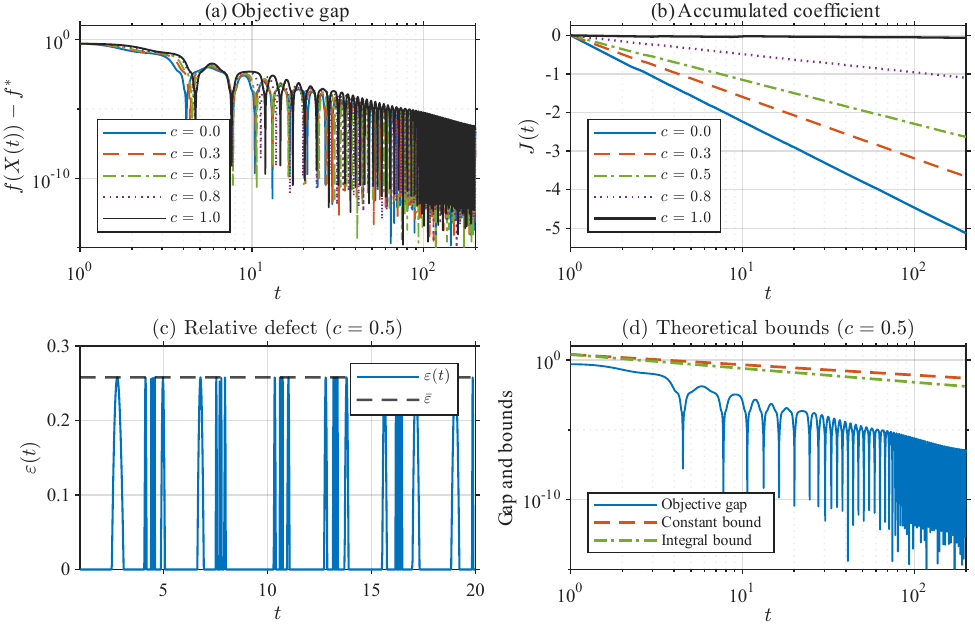}
\caption{Numerical results for the logarithmically oscillating objective. (a) The objective gap decreases overall for all tested error levels. (b) The accumulated coefficient is shown for different values of \(c\). (c) The relative convexity defect takes positive values but remains below \(\bar\varepsilon\). (d) The integral bound is no larger than the constant-defect bound.}
\label{fig:gupta_comparison}
\end{figure*}

\subsection{Nonconvex objectives with relative gradient errors}
\label{ex:gupta}

Consider the even function introduced in \cite[Example~25]{GuptaWojtowytsch2025},
\[
f(x)=\begin{cases}
\frac{x^2}{2}(1+a\sin(2R\log|x|)),&x\ne0,\\
0,&x=0,
\end{cases}
\]
where $0<a<1$ and $R>0$. Since
$(1-a)x^2/2\le f(x)\le(1+a)x^2/2$, its unique global minimizer is $x^*=0$, with $f^*=0$. Writing $\theta=2R\log|x|$ for $x\ne0$, we have
\begin{align*}
f'(x)&=x(1+a\sin\theta+aR\cos\theta),\\
f''(x)&=1+a(1-2R^2)\sin\theta+3aR\cos\theta.
\end{align*}
In particular, $f'(0)=0$ and $f'$ is globally Lipschitz with constant $L=1+a\sqrt{1+5R^2+4R^4}$, although $f$ is not twice continuously differentiable at zero.

The convexity defect is
\[
\beta(x)=-\frac{x^2}{2}(1+a\sin\theta+2aR\cos\theta).
\]
If $a\sqrt{1+4R^2}>1$, then $\beta(x)>0$ at points arbitrarily close to zero. Thus neither the strong aiming condition in \cite{GuptaWojtowytsch2025} nor the quasi-strong convexity condition in \cite[Definition~2.2]{AujolDossalRondepierre2022} holds on any neighborhood of the minimizer. In particular, $f$ is nonconvex. Nevertheless,
\[
\inf_{x\ne0}\frac{xf'(x)}{f(x)}
=2-\frac{2aR}{\sqrt{1-a^2}}=: \gamma_*.
\]
Indeed, the minimum of $\cos\theta/(1+a\sin\theta)$ is $-1/\sqrt{1-a^2}$, attained when $\sin\theta=-a$ and $\cos\theta<0$. Hence the parameter range
\[
\frac{1}{\sqrt{1+4R^2}}<a<\frac{1}{\sqrt{1+R^2}}
\]
ensures $0<\gamma_*<1$ and Assumption~\ref{ass:rn} holds globally with $\bar\varepsilon=1-\gamma_*$.

Consider now the perturbed Nesterov dynamics
\[
\ddot X+\frac3t\dot X+\left(1-\frac{c\sin t}{t}\right)f'(X)=0,
\qquad t\ge1.
\]
The relative gradient error is given by
$\delta(t)=e(t)f'(X(t))$, where
$e(t)=c\sin(t)/t$ and $|e(t)|\leq c/t$. By Corollary~\ref{cor:graderr}, if $c\sqrt L<2\sqrt{\gamma_*}$, then
\begin{align*}
f(X(t))&\le V(1)t^{-p},\\
p&=1+\gamma_*-\sqrt{(1-\gamma_*)^2+c^2L}>0.
\end{align*}
For $a=0.3$ and $R=2$, we obtain $\gamma_*\approx0.74206$ and $L\approx3.76586$. The componentwise estimate $q_g\le\bar\varepsilon+c\sqrt L$ requires $c<0.38239$, whereas Corollary~\ref{cor:graderr} permits $c<0.88780$. Taking $c=0.5$ gives $p\approx0.73807$ and, by quadratic growth, $|X(t)|=O(t^{-p/2})$.

\begin{figure*}[!htbp]
\centering
\includegraphics[
    width=\textwidth,
    height=0.42\textheight,
    keepaspectratio
]{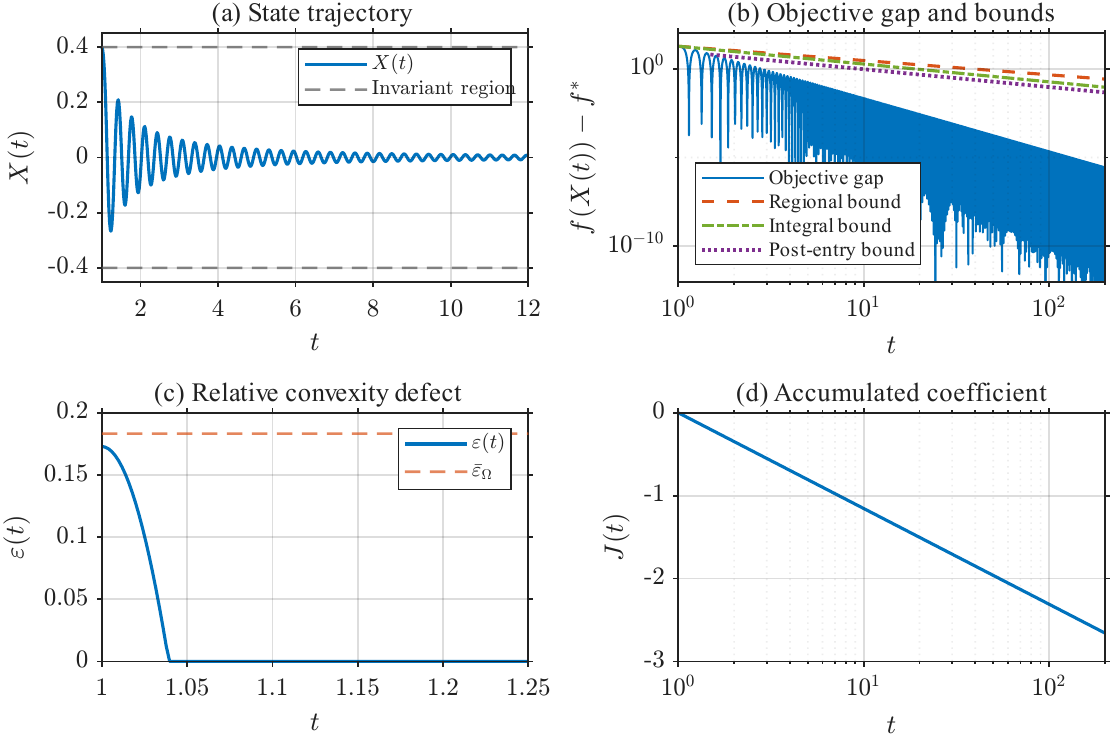}
\caption{Numerical results for the Rastrigin objective. (a) The trajectory remains within the analytically established invariant region and approaches the global minimizer. (b) The objective gap remains below the three theoretical bounds. (c) The initially positive relative convexity defect rapidly vanishes. (d) The accumulated coefficient $J(t)$ decreases over the simulated interval.}
\label{fig:rastrigin_comparison}
\end{figure*}

For illustration, we solve the dynamics with $X(1)=1$, $\dot X(1)=0$ on $[1,200]$ for $c\in\{0,0.3,0.5,0.8,1\}$ using an adaptive explicit Runge--Kutta method (relative tolerance $10^{-10}$, absolute tolerance $10^{-12}$, maximum step $0.01$). Define the trajectory-dependent defect $\varepsilon(t)=[\beta(X(t))]_+/f(X(t))$ when $X(t)\ne0$, and zero otherwise. Figure~\ref{fig:gupta_comparison} illustrates the objective gaps, the integral coefficient, and the repeated positive defects. The cases $c=0.5$ and $c=0.8$ satisfy the improved constant sufficient condition but not the componentwise one. For $c=1$, neither constant condition holds; finite-time numerical decay alone does not establish asymptotic convergence.

\subsection{Convergence beyond global quasar-convexity}
\label{ex:rastrigin}

Consider the one-dimensional Rastrigin function
\cite[Appendix A, Eq.~(A.5)]{Kramer2016},
\[
f(x)=x^2+10(1-\cos(2\pi x)).
\]

Its unique global minimizer is $x^*=0$, with $f^*=0$, and its gradient is globally Lipschitz with $L=2+40\pi^2$. The function is not convex since $f''(1/2)<0$, and it is not globally quasar-convex for any positive parameter since $(3/4)f'(3/4)=9/8-15\pi<0$.
Consider the perturbed dynamics
\[
\ddot X+\frac3t\dot X+\left(1-\frac ct\right)f'(X)=0,
\qquad c=0.05,
\]
with $X(1)=0.4$ and $\dot X(1)=0$. Thus $\delta(t)=(c/t)f'(X(t))$. At the initial point, $\beta(0.4)\approx3.1575>0$.

\medskip
\noindent\textit{A priori verification.}
Define $H(t)=\dot X(t)^2/[2(1-c/t)]+f(X(t))$. Direct differentiation gives
\[
\dot H=-\left(\frac{3}{t(1-c/t)}+
\frac{c}{2t^2(1-c/t)^2}\right)\dot X^2\le0.
\]
Hence $f(X(t))\le H(t)\le f(0.4)$. Since $f$ is even and strictly increasing on $[0,1/2]$, the connected component of $\{x:f(x)\le f(0.4)\}$ containing $X(1)=0.4$ is $[-0.4,0.4]$. The continuous trajectory remains in this component, so $|X(t)|\le0.4$ for all $t\ge1$.
For $|x|\le0.4$, put $u=2\pi x$. Since $u\cot(u/2)$ is decreasing on $(0,\pi)$, we have
\[
u\sin u\ge\gamma_\Omega(1-\cos u),\qquad
\gamma_\Omega=\frac{4\pi}{5}\cot\frac{2\pi}{5}\approx0.8166.
\]
Consequently $xf'(x)\ge\gamma_\Omega f(x)$ throughout this region. Assumption~\ref{ass:rn} therefore holds along the trajectory with $\varepsilon=1-\gamma_\Omega$, although global quasar-convexity fails.

\medskip
\noindent\textit{Convergence estimates.}
Since $c\sqrt L\approx0.9960<2\sqrt{\gamma_\Omega}\approx1.8073$, Corollary~\ref{cor:graderr} gives $f(X(t))=O(t^{-p_1})$, where
\[
p_1=1+\gamma_\Omega-\sqrt{(1-\gamma_\Omega)^2+c^2L}\approx0.8039.
\]
The direct componentwise sufficient condition $c\sqrt L<\gamma_\Omega$ fails for these constants. Moreover, $f(x)\ge x^2$ implies $X(t)\to0$. Hence there exists a finite $T$ such that $|X(t)|\le0.2$ for all $t\ge T$. On this interval in state space $f$ is convex, so we may take $\varepsilon(t)=0$ for $t\ge T$ and $\varepsilon(t)=1-\gamma_\Omega$ before $T$. The integral estimate of Corollary~\ref{cor:graderr} then yields
\[
f(X(t))=O(t^{-p_2}),\qquad p_2=2-c\sqrt L\approx1.0040.
\]

\begin{figure*}[!htbp]
\centering
\includegraphics[
    width=\textwidth,
    height=0.42\textheight,
    keepaspectratio
]{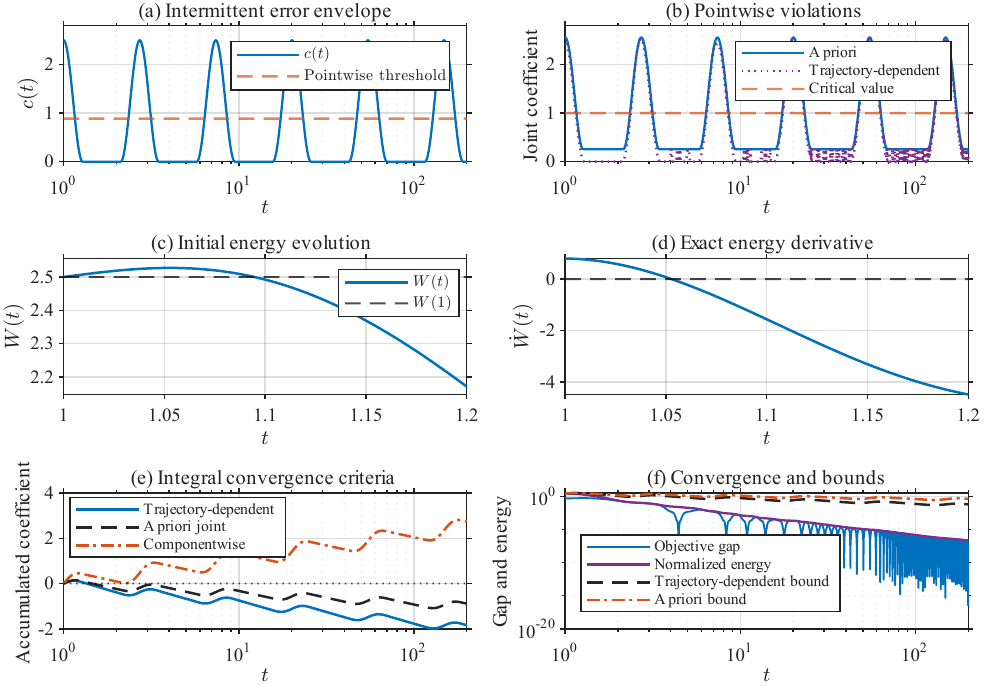}
\caption{Numerical results under intermittent relative gradient errors. (a) The error envelope repeatedly exceeds the pointwise sufficient threshold. (b) Both joint coefficients repeatedly exceed unity. (c) The normalized Lyapunov energy initially increases. (d) Its exact derivative confirms this nonmonotonic behavior. (e) The joint integral criterion guarantees convergence, whereas the componentwise criterion fails to do so. (f) The objective gap and normalized energy remain below the corresponding integral bounds.}
\label{fig:intermittent}
\end{figure*}

Thus the initial convexity defect does not enter the asymptotic exponent in this estimate. These are sufficient rates, not sharp rates. In fact, for this particular scalar rescaling of the gradient, the alternative energy $\widetilde V=t^2(1-c/t)f(X)+2v^2$ satisfies $\dot{\widetilde V}=2t(1-c/t)\beta(X)+cf(X)$. After $T$, $\dot{\widetilde V}\le c\widetilde V/[t(t-c)]$, whose coefficient is integrable, giving $f(X(t))=O(t^{-2})$. This stronger sufficient exponent of $2$, compared with $p_1\approx0.803897$ and $p_2\approx1.004028$, quantifies the conservatism of the general criterion in this example.

\medskip
\noindent\textit{Numerical illustration.}
Figure~\ref{fig:rastrigin_comparison} shows a numerical solution on $[1,200]$ obtained using an adaptive explicit Runge--Kutta method with relative tolerance $10^{-10}$, absolute tolerance $10^{-12}$ and maximum step $0.01$. Using the positive part of $\beta(X)/f(X)$ (zero at the minimizer) as the relative defect, the accumulated defect at $t=200$ is approximately $0.00443$, and $J(200)\approx-2.65746$. The numerical mechanical energy $H$ falls below $f(0.2)$ near $t=1.49$. These observations illustrate the analytical estimates; the convergence guarantee does not depend on the numerical solution.

\subsection{Convergence under intermittent relative gradient errors}
\label{sec:intermittent}

Suppose Assumptions~\ref{ass:smooth} and \ref{ass:rn} hold with $0\le\varepsilon(t)\le\bar\varepsilon<1$, and the relative gradient error satisfies the hypothesis of Corollary~\ref{cor:graderr} with $0\le c(t)\le C$, where $C>0$. Define the logarithmically weighted mean amplitude
\[
D_c(t)=\frac{1}{\log(t/t_0)}\int_{t_0}^t\frac{c(s)}{Cs}\,ds,\qquad t>t_0.
\]
\begin{proposition}[Intermittent relative errors]
\label{prop:intermittent}
If
\[
\limsup_{t\to\infty}D_c(t)<
\frac{1-\bar\varepsilon}{q_g(\bar\varepsilon,C,L)-\bar\varepsilon},
\]
then $f(X(t))-\fs=O(t^{-2\eta})$ for every $0<\eta<1-\bar\varepsilon-(q_g(\bar\varepsilon,C,L)-\bar\varepsilon)\limsup_{t\to\infty}D_c(t)$.
If $c$ vanishes outside a measurable set $\mathcal B$, the same conclusion holds with $D_c$ replaced by the logarithmically weighted duty cycle
\[
D_{\mathcal B}(t)=\frac{1}{\log(t/t_0)}\int_{t_0}^t\frac{\mathbf 1_{\mathcal B}(s)}{s}\,ds.
\]
\end{proposition}
\begin{proof}
The map $c\mapsto q_g(\bar\varepsilon,c,L)$ is convex on $[0,C]$ and $q_g(\bar\varepsilon,0,L)=\bar\varepsilon$. Monotonicity in $\varepsilon$ and the chord bound give
\[
q_g(\varepsilon(t),c(t),L)\le\bar\varepsilon+
\frac{c(t)}C(q_g(\bar\varepsilon,C,L)-\bar\varepsilon).
\]
Integration against $dt/t$ gives the claimed rate by Corollary~\ref{cor:graderr}. Indeed, for each stated $\eta$, the accumulated coefficient is at most $-\eta\log(t/t_0)$ for all sufficiently large $t$. The second claim follows from $c/C\le\mathbf 1_{\mathcal B}$.
\end{proof}
The proposition does not require periodicity. The logarithmic weighting follows from the \(1/t\) coefficient in the differential inequality.

\medskip
\noindent\textit{Illustration.} Return to the objective in Section~\ref{ex:gupta}, with $a=0.3$, $R=2$, $t_0=1$, and set $C=2.5$. Let $d(\tau)=\operatorname{dist}(\tau,\mathbb Z)$ and define the continuously differentiable error envelope
\[
c(t)=\begin{cases}
C\cos^2(2\pi d(\log t)),&d(\log t)\le1/4,\\
0,&d(\log t)>1/4.
\end{cases}
\]
Take $\delta(t)=c(t)f'(X(t))/t$. The envelope is periodic in logarithmic time, with perturbation-free intervals. Its normalized mean amplitude is $1/4$, whereas its support occupies half of each logarithmic period. The amplitude bound, rather than the support-only bound, is therefore used here. Writing $Q=q_g(\bar\varepsilon,C,L)$, we obtain
\[
\overline q_g\le\tfrac34\bar\varepsilon+\tfrac14 Q
=:q_b\approx0.832988<1.
\]
Periodicity gives $\int_1^t(q_g(\bar\varepsilon,c(s),L)-1)ds/s\le(q_b-1)\log t+O(1)$. Consequently $f(X(t))=O(t^{-2(1-q_b)})$, with $2(1-q_b)\approx0.334024$, and $|X(t)|=O(t^{-(1-q_b)})$ by quadratic growth. At the pulse maxima, even $q_g(0,C,L)=C\sqrt L/2>1$. Thus the pointwise sufficient condition fails on infinitely many intervals, even with the actual nonnegative defect. The componentwise bound $\bar\varepsilon+c(t)\sqrt L$ has logarithmic mean $\bar\varepsilon+C\sqrt L/4\approx1.470806>1$, and its integral test fails even with the actual defect, since $C\sqrt L/4>1$.

For $X(1)=1$, $\dot X(1)=0$, let $W=V/t^2$ and $v=X+t\dot X/2$. The exact identity in Lemma~\ref{lem:identity} gives
\[
\dot W=\frac2t\left(-Xf'(X)+\frac{c(t)}t vf'(X)-\frac{2v^2}{t^2}\right).
\]
Since $v(1)=1$, $f'(1)=1.6$ and $c(1)=2.5$, we have $\dot W(1)=0.8>0$. Hence \(W\) increases on an initial interval, although \(W(t)\to0\). Note that \(q_g>1\) does not imply \(\dot W>0\).

A better rate can be obtained for this scalar perturbation. Set $e(t)=c(t)/t$. Since $c(t)$ is bounded and continuously differentiable in logarithmic time with bounded logarithmic-time derivative, $e'(t)=O(t^{-2})$ and $e(t)<1$ for all sufficiently large $t$. On that tail, the alternative energy $\widetilde V=t^2(1-e(t))f(X)+2v^2$ satisfies
\[
\dot{\widetilde V}=2t(1-e(t))\beta(X)-t^2e'(t)f(X)
\le\left(\frac{2\bar\varepsilon}{t}+\frac{|e'(t)|}{1-e(t)}\right)\widetilde V.
\]
The second coefficient is integrable on the tail, giving $f(X(t))=O(t^{-2\gamma_*})$. The rate obtained from Corollary 3 is therefore not sharp in this example. The general norm-envelope result does not require a scalar gradient rescaling or differentiability of the envelope.

\section{Discussion, Limitations and Conclusions}

In this work, we examined the convergence of the classical continuous-time Nesterov dynamics in the presence of both violations of the convexity inequality relative to a global minimizer and gradient errors. Theorem~\ref{thm:main} estimates their combined effect on the Lyapunov energy. In the convex case, Corollary~\ref{cor:rates} recovers the objective-value rate $O(t^{-2})$ established in \cite{attouch2018fast} for damping $3/t$ and perturbations satisfying $\int_{t_0}^{\infty}t\|\delta(t)\|\,dt<\infty$. The same rate is preserved under the additional weighted integrability condition on the relative convexity defect in the nonconvex case.

For a unique minimizer, the strong aiming and quasi-strong convexity inequalities in \cite{GuptaWojtowytsch2025,AujolDossalRondepierre2022} imply $\beta(x)\le-\mu\|x-X^*\|^2/2$. The global quasar-type inequality of \cite{GaoSunHe2026} implies $\varepsilon=\max\{0,1-\kappa\}$. Our trajectory-dependent integral criterion imposes neither a quadratic margin nor a pointwise upper bound of one on the admissible defect. The comparison is restricted to the geometric assumptions. The discrete relative-error analyses in \cite{VasinEtAl2023,KornilovEtAl2025} address accelerated iteration complexity; our continuous-time criterion instead allows intermittent violations of the joint threshold. Our thresholds improve the componentwise bounds. The recent Lyapunov analysis of He and Fang \cite{HeFang2027} establishes exponential convergence
for constant-damping primal--dual Nesterov dynamics under strong convexity--concavity. In contrast, our analysis permits temporary increases
of the normalized energy under simultaneous geometric
defects and gradient perturbations.

The analysis has some limitations. First, the relative convexity defect depends on the trajectory and the chosen global minimizer. Since the latter is generally unknown, the integral conditions may be difficult to verify a priori unless suitable bounds can be established independently of the trajectory. Section 4 gives examples where these conditions can be verified a priori. Second, objective-value convergence does not in general imply convergence of the trajectory to a particular minimizer. Under an additional quadratic growth condition relative to the chosen minimizer, the objective-value estimates immediately yield corresponding distance estimates, but we do not study trajectory and velocity convergence in general. Third, the quadratic-form maximization is exact for the derived energy inequality, but the preceding estimates need not be tight for the original dynamics. Consequently, the thresholds and convergence rates need not be optimal. The numerical illustrations do not establish asymptotic convergence independently of the analytical conditions.

The indefinite Lyapunov approach allows us to study the effects of non-convexity and gradient errors without modifying the classical Nesterov dynamics. The results show that convergence is possible even when the normalized Lyapunov function increases over certain time intervals. Future work will focus on obtaining less conservative conditions, investigating the sharpness of the thresholds, and extending the results to discrete-time algorithms.

\FloatBarrier
\appendix
\section{Additional derivations}
\paragraph{Why the relative defect is useful.} The energy splits into two nonnegative terms $a=t^2(f-f^*)$ and $b=2\|v\|^2$. The geometric contribution is bounded by $2\varepsilon a/t$, not merely by $2\varepsilon V/t$. Keeping this distinction is essential: the perturbation contribution is controlled by the momentum term, and the two terms cannot independently attain their maxima when $a+b=V$. For $V>0$, the normalized variable $z=\sqrt{b/V}$ ranges over $[0,1]$. Maximizing the concave quadratic $\varepsilon(1-z^2)+\rho z/\sqrt2$ gives the interior maximizer $z=\rho/(2\sqrt2\varepsilon)$ when admissible and the endpoint $z=1$ otherwise. If $V=0$, both energy components vanish and the original derivative inequality holds directly. This explains the two branches of Theorem~\ref{thm:threshold}.

\paragraph{Comparison at zero energy.} The regularized square root $\sqrt{V+\kappa^2}$ avoids division by zero. Its derivative is bounded by $\varepsilon\sqrt{V+\kappa^2}/t+\theta/\sqrt2$. Multiplication by the integrating factor $e^{-\Lambda}$ cancels the homogeneous term. Integration on a finite interval followed by $\kappa\downarrow0$ gives the estimate of Theorem~\ref{thm:main}, including times at which the energy vanishes.

\paragraph{Logarithmic averaging.} Set $\tau=\log(t/t_0)$, so $d\tau=dt/t$. The normalized-energy comparison inequality becomes an ordinary exponential comparison in $\tau$. A negative mean of $q_g-1$ in this variable produces polynomial decay in physical time. In Proposition~\ref{prop:intermittent}, the chord bound replaces the nonlinear coefficient by an affine function of the prescribed amplitude. The strict limsup inequality supplies a positive margin for all sufficiently large times; the finite initial interval changes only the multiplicative constant in the rate.

For the energy identity, differentiation of $v=X-X^*+t\dot X/2$ gives $\dot v=(3\dot X+t\ddot X)/2=t(\delta-\nabla f)/2$. Hence
\begin{align*}
\dot V&=2t(f-f^*)+t^2\langle\nabla f,\dot X\rangle+4\langle v,\dot v\rangle\\
&=2t(f-f^*)-2t\langle X-X^*,\nabla f\rangle+2t\langle v,\delta\rangle.
\end{align*}
For the relative gradient bound, the characteristic polynomial of the symmetric matrix in Corollary~\ref{cor:graderr} is $\lambda^2-\varepsilon\lambda-c^2L/4$. Its larger root is $q_g$. With $\varepsilon=1-\gamma$, the inequality $q_g<1$ is equivalent to $\sqrt{(1-\gamma)^2+c^2L}<1+\gamma$. Both sides are nonnegative; squaring yields $c^2L<4\gamma$.
For the intermittent example, write $\tau=\log t$. The mean normalized amplitude is $\int_{-1/4}^{1/4}\cos^2(2\pi\tau)\,d\tau=1/4$. Convexity of $q_g(\bar\varepsilon,c,L)$ in $c$ gives its chord bound on $[0,C]$. Integrating over each complete logarithmic period and bounding the remaining partial period gives the stated $O(1)$ remainder. Finally, differentiating $W=V/t^2$ gives $\dot W=\dot V/t^2-2V/t^3$, which yields the exact derivative in Section~4.3.

\subsection{Details of the geometric estimates in Section 4}
For the logarithmically oscillating objective, let $\theta=2R\log|x|$
for $x\ne0$. Direct differentiation gives
\begin{align*}
f'(x)&=x(1+a\sin\theta+aR\cos\theta),\\
f''(x)&=1+a(1-2R^2)\sin\theta+3aR\cos\theta.
\end{align*}
The second expression is bounded by $L=1+a\sqrt{1+5R^2+4R^4}$
in absolute value. The first expression extends continuously to zero
with $f'(0)=0$. The mean value theorem on each half-line, and the
triangle inequality across zero, establish global Lipschitz continuity.
Since $f(x)\ge(1-a)x^2/2$, the origin is the unique minimizer.
The ratio $xf'(x)/f(x)$ is
$2+2aR\cos\theta/(1+a\sin\theta)$.
Differentiating the last quotient gives
$-(\sin\theta+a)/(1+a\sin\theta)^2$; its minimum is
$-1/\sqrt{1-a^2}$. Thus the stated $\gamma_*$ is attained for
$\sin\theta=-a$ and $\cos\theta<0$.

For the Rastrigin example, set $e=c/t$ and $y=\dot X$.
Differentiating $H=y^2/[2(1-e)]+f(X)$ and substituting
$\dot y=-3y/t-(1-e)f'(X)$ gives
\[
\dot H=-\frac{3y^2}{t(1-e)}+\frac{e'y^2}{2(1-e)^2}.
\]
Since $e'=-c/t^2$, $H$ is nonincreasing. To verify the regional
quasar inequality, write $u=2\pi x$ and note that
$u\sin u/(1-\cos u)=u\cot(u/2)$ for $0<|u|<\pi$.
For positive $u$ its derivative is
$(\sin u-u)/(2\sin^2(u/2))<0$. On the invariant interval this
ratio is therefore at least $\gamma_\Omega$. Since
$2x^2\ge\gamma_\Omega x^2$, adding the two terms gives the
claimed bound on $xf'(x)$. Also $f''(x)>0$ for $|x|\le0.2$.
Once $H<f(0.2)$, continuity and monotonicity of $H$ prevent
subsequent exit from this smaller interval. The numerically detected
entry time is illustrative, not a rigorous numerical enclosure.

\subsection{Alternative energy for scalar gradient rescaling}
For $\delta=e(t)\nabla f(X)$ with $e<1$, define
$\widetilde V=t^2(1-e)(f-f^*)+2\|v\|^2$.
Differentiating and using $\dot v=-t(1-e)\nabla f/2$ yields
\[
\dot{\widetilde V}=2t(1-e)B-t^2e'(f-f^*).
\]
If $B\le\bar\varepsilon(f-f^*)$, then
\[
\dot{\widetilde V}\le
\left(\frac{2\bar\varepsilon}{t}+
\frac{|e'|}{1-e}\right)\widetilde V.
\]
On a tail where $1-e$ is bounded away from zero and $e'$ is
absolutely integrable, integration gives
$\widetilde V=O(t^{2\bar\varepsilon})$, hence
$f-f^*=O(t^{-2(1-\bar\varepsilon)})$.
For the intermittent example, $e(t)=C\max(0,\cos(2\pi\log t))^2/t$;
writing $e(t)=g(\log t)/t$ gives
$e'(t)=(g'(\log t)-g(\log t))/t^2$.
Both $g$ and $g'$ are bounded. This explains the stronger rate for
this special scalar error, without asserting it for general norm-bounded
perturbations.

\section{MATLAB reproducibility scripts}\label{app:matlab}
The scripts below reproduce the numerical models and plotted quantities. Axis limits and cosmetic formatting may differ from the publication figures.
\subsection{Logarithmically oscillating objective}
\begin{lstlisting}
clear; clc; close all;
a=0.3; R=2; t0=1; Tf=200; x0=1; y0=0;
C=[0 0.3 0.5 0.8 1];
L=1+a*sqrt(1+5*R^2+4*R^4);
gamma=2-2*a*R/sqrt(1-a^2); E=max(0,1-gamma);
assert(gamma>0,'Positive quasar constant required');
phase=@(x) 2*R*log(max(abs(x),realmin));
f=@(x) 0.5*x.^2.*(1+a*sin(phase(x)));
df=@(x) x.*(1+a*sin(phase(x))+a*R*cos(phase(x)));
tspan=linspace(t0,Tf,100001);
opts=odeset('RelTol',1e-10,'AbsTol',1e-12,'MaxStep',0.01);
figure('Color','w'); tiledlayout(2,2);
for c=C
    ode=@(t,z) [z(2);-3*z(2)/t-(1-c*sin(t)/t)*df(z(1))];
    [t,z]=ode45(ode,tspan,[x0;y0],opts);
    X=z(:,1); F=f(X); th=phase(X);
    eps_t=max(0,1-2*(1+a*sin(th)+a*R*cos(th))./(1+a*sin(th)));
    eps_t(X==0)=0;
    q=0.5*(eps_t+sqrt(eps_t.^2+c^2*L));
    J=cumtrapz(t,(q-1)./t);
    p=2-E-sqrt(E^2+c^2*L);
    W0=f(x0)+2*(x0+t0*y0/2)^2/t0^2;
    B=W0*(t0./t).^p; BI=W0*exp(2*J);
    name=sprintf('c=%.1f',c);
    nexttile(1); hold on; loglog(t,max(F,realmin),'DisplayName',name);
    nexttile(2); hold on; semilogx(t,J,'DisplayName',name);
    if abs(c-0.5)<1e-10
        nexttile(3); plot(t,eps_t); hold on; yline(E,'--'); xlim([1 20]);
        nexttile(4); loglog(t,max(F,realmin),t,B,'--',t,BI,':','LineWidth',1.1); legend('Gap','Constant bound','Integral bound');
    end
    fprintf('c=%.1f p=%.6f F(T)=%.6g max eps=%.6f J(T)=%.6f max F/B=%.6f\n',c,p,F(end),max(eps_t),J(end),max(F./B));
end
nexttile(1); set(gca,'XScale','log','YScale','log'); xlabel('t'); ylabel('Objective gap'); legend('Location','best'); grid on;
nexttile(2); set(gca,'XScale','log'); xlabel('t'); ylabel('J(t)'); legend('Location','best'); grid on;
nexttile(3); xlabel('t'); ylabel('Relative defect (c=0.5)'); grid on;
nexttile(4); xlabel('t'); ylabel('Gap and bounds (c=0.5)'); grid on;
exportgraphics(gcf,'gupta_comparison_matlab.pdf','ContentType','vector');
fprintf('gamma=%.8f L=%.8f old threshold=%.8f new threshold=%.8f\n',gamma,L,gamma/sqrt(L),2*sqrt(gamma/L));
\end{lstlisting}
\subsection{Rastrigin objective}
\begin{lstlisting}
clear; close all; clc;
c=.05; L=2+40*pi^2; gamma=.8*pi*cot(.4*pi);
p1=1+gamma-sqrt((1-gamma)^2+c^2*L); p2=2-c*sqrt(L);
f=@(x) x.^2+20*sin(pi*x).^2;
df=@(x) 2*x+20*pi*sin(2*pi*x);
opts=odeset('RelTol',1e-10,'AbsTol',1e-12,'MaxStep',.01);
[t,z]=ode45(@(t,z)[z(2);-3*z(2)/t-(1-c/t)*df(z(1))],linspace(1,200,100001),[.4;0],opts);
x=z(:,1); y=z(:,2); F=f(x);
epsval=max(F-x.*df(x),0)./max(F,realmin);
H=y.^2./(2*(1-c./t))+F;
W=F+2*(x+t.*y/2).^2./t.^2;
Lambda=cumtrapz(t,epsval./t);
J=cumtrapz(t,(.5*(epsval+sqrt(epsval.^2+c^2*L))-1)./t);
k=find(H<f(.2),1); B=W(1)*exp(2*J);
fprintf('gamma=%.8f, p1=%.8f, p2=%.8f\n',gamma,p1,p2);
fprintf('Lambda=%.8f, J=%.8f, max|X|=%.8f\n',Lambda(end),J(end),max(abs(x)));
figure('Color','w','Position',[100 100 900 600]);
subplot(2,2,1); plot(t,x,'LineWidth',1.5); hold on;
yline(.4,'--'); yline(-.4,'--','HandleVisibility','off');
xlim([1 12]); ylim([-.45 .45]); xlabel('t'); ylabel('X(t)');
legend('X(t)','Invariant region'); title('(a) State trajectory'); grid on;
subplot(2,2,2); loglog(t,F,t,W(1)*t.^(-p1),'--',t,B); hold on;
if ~isempty(k)
 loglog(t(k:end),W(k)*(t(k)./t(k:end)).^p2,':');
 fprintf('Numerical energy entry time=%.8f\n',t(k));
 legend('Objective gap','Regional bound','Integral bound','Post-entry bound');
else
 legend('Objective gap','Regional bound','Integral bound');
end
xlabel('t'); ylabel('Objective gap'); title('(b) Objective gap and bounds');
xlim([1 200]); ylim([1e-12 1e2]); grid on;
subplot(2,2,3); plot(t,epsval,'LineWidth',1.5); hold on;
yline(1-gamma,'--'); xlim([1 1.25]); ylim([0 .2]);
xlabel('t'); ylabel('Relative defect'); title('(c) Relative convexity defect'); grid on;
subplot(2,2,4); semilogx(t,J,'LineWidth',1.5);
xlabel('t'); ylabel('J(t)'); title('(d) Accumulated coefficient'); grid on;
set(findall(gcf,'Type','axes'),'FontSize',12,'FontName','Times New Roman');
set(findall(gcf,'Type','legend'),'FontSize',10);
exportgraphics(gcf,'rastrigin_comparison_matlab.pdf','ContentType','vector');
\end{lstlisting}
\subsection{Intermittent relative gradient errors}
\begin{lstlisting}
clear; clc; close all;
a=.3; R=2; C=2.5; L=1+a*sqrt(1+5*R^2+4*R^4);
gamma=2-2*a*R/sqrt(1-a^2); E=1-gamma;
phase=@(x) 2*R*log(max(abs(x),realmin));
f=@(x) .5*x.^2.*(1+a*sin(phase(x)));
df=@(x) x.*(1+a*sin(phase(x))+a*R*cos(phase(x)));
c=@(t) C*max(0,cos(2*pi*log(t))).^2;
opts=odeset('RelTol',1e-10,'AbsTol',1e-12,'MaxStep',.01);
[t,z]=ode45(@(t,z)[z(2);-3*z(2)/t-(1-c(t)/t)*df(z(1))],linspace(1,200,100001),[1;0],opts);
x=z(:,1); v=x+t.*z(:,2)/2; F=f(x); ct=c(t);
W=F+2*v.^2./t.^2;
dW=2./t.*(-x.*df(x)+ct.*v.*df(x)./t-2*v.^2./t.^2);
th=phase(x);
epsval=max(0,1-2*(1+a*sin(th)+a*R*cos(th))./(1+a*sin(th)));
epsval(x==0)=0;
q=.5*(epsval+sqrt(epsval.^2+L*ct.^2));
qb=.5*(E+sqrt(E^2+L*ct.^2));
qo=E+sqrt(L)*ct;
J=cumtrapz(t,(q-1)./t);
Jb=cumtrapz(t,(qb-1)./t);
Jo=cumtrapz(t,(qo-1)./t);
figure('Color','w','Units','centimeters','Position',[2 2 17.5 12]);
tiledlayout(3,2,'TileSpacing','compact');
nexttile; semilogx(t,ct); yline(2*sqrt(gamma/L),'--'); title('(a) Error envelope'); grid on;
nexttile; semilogx(t,qb,t,q,':'); yline(1,'--'); title('(b) Pointwise violations'); legend('A priori','Trajectory-dependent'); grid on;
nexttile; plot(t,W); yline(W(1),'--'); xlim([1 1.2]); title('(c) Initial energy'); grid on;
nexttile; plot(t,dW); yline(0,'--'); xlim([1 1.2]); title('(d) Exact derivative'); grid on;
nexttile; semilogx(t,J,t,Jb,'--',t,Jo,'-.'); legend('Joint','A priori','Componentwise'); title('(e) Integral criteria'); grid on;
nexttile; loglog(t,max(F,realmin),t,W,t,W(1)*exp(2*J),'--',t,W(1)*exp(2*Jb),'-.'); legend('Gap','Energy','Joint bound','A priori bound'); title('(f) Convergence and bounds'); grid on;
fprintf('Initial derivative = %.8f\n',dW(1));
exportgraphics(gcf,'intermittent_matlab.pdf','ContentType','vector');
\end{lstlisting}

\FloatBarrier
\section*{Numerical implementation and reproducibility}
The numerical simulations were performed in MATLAB R2025b using
\texttt{ode45}, an adaptive explicit Dormand--Prince Runge--Kutta
(4,5) solver. The second-order equation was written as a first-order
system in $(X,\dot X)$. The solver settings were
\texttt{RelTol}=\(10^{-10}\), \texttt{AbsTol}=\(10^{-12}\), and
\texttt{MaxStep}=\(0.01\). The output was evaluated at 100001 equally
spaced time points on $[1,200]$; internal integration steps were
selected adaptively. Accumulated coefficients were evaluated using
\texttt{cumtrapz} on the output grid. The initial conditions and
perturbation parameters are specified in Section~4. The scripts in
Appendix~\ref{app:matlab} provide the numerical models and plotted
quantities; graphical formatting may differ from the figures in the text.

\section*{Declaration of generative AI and AI-assisted technologies in the manuscript preparation process}
During the preparation of this work, the authors used ChatGPT (OpenAI)
to assist in developing illustrative examples based on objective
functions taken from the literature, preparing MATLAB codes for
numerical simulations, and improving the presentation of the manuscript.
The numerical simulations were performed and the corresponding figures
were generated by the authors using MATLAB. After using this tool,
the authors reviewed and edited the content as needed and take full
responsibility for the mathematical correctness of the results and the
content of the published article.

\end{document}